\documentclass[11pt]{amsart}
\usepackage[margin=1.15in]{geometry}
\usepackage{amssymb,amsmath,mathtools}
\usepackage{tikz}
\usepackage{booktabs}
\usepackage[hidelinks]{hyperref}
\usepackage{enumitem}

\newtheorem{theorem}{Theorem}[section]
\newtheorem{lemma}[theorem]{Lemma}
\newtheorem{proposition}[theorem]{Proposition}
\newtheorem{corollary}[theorem]{Corollary}
\newtheorem{conjecture}[theorem]{Conjecture}
\theoremstyle{definition}
\newtheorem{definition}[theorem]{Definition}

\newcommand{\Av}{\mathrm{Av}}
\newcommand{\INF}{\mathrm{INF}}
\newcommand{\FIN}{\mathrm{FIN}}
\newcommand{\PER}{\mathrm{PER}}
\newcommand{\ISP}{\mathrm{ISP}}
\newcommand{\rev}{\mathrm{rev}}
\newcommand{\opp}{\mathrm{opp}}
\newcommand{\col}{\mathrm{col}}
\newcommand{\mE}{\mathsf E}
\newcommand{\mN}{\mathsf N}
\newcommand{\mW}{\mathsf W}
\newcommand{\mS}{\mathsf S}
\newcommand{\G}{\mathfrak G}
\newcommand{\Z}{\mathbb Z}

\title{The polyomino inclusion problem is undecidable}
\author{Andrey Marikov}
\email{andrew.marikov@gmail.com}
\date{December 2026}

\begin{document}
\begin{abstract}
Given a finite family $F$ of polyominoes, are there finitely or infinitely many polyominoes that contain no member of $F$? This question was posed by Yann David in 1997. We show that it is undecidable; more precisely, the set of families with infinitely many avoiders is $\Pi^0_1$-complete. This holds whether polyominoes are considered up to translation, up to rotation, or up to rotation and reflection, and even for families consisting of snake polyominoes of a single size. The proof is a computable reduction from the infinite snake tiling problem for Wang tiles, building on D.~Moews's observation that the question reduces to snakes. As consequences, a conjecture of David, that infinitely many avoiders always yield an avoiding snake whose move sequence is eventually periodic, is false, and the size of the largest avoider (when there are finitely many) is not bounded by any computable function of the family. On the positive side, we show that periodic avoiding snakes have zero net turning, that uniformly ballistic avoiding snakes force periodic ones, and that the problem is decidable for a natural class of ``directed'' families. We also report complete computer-assisted classifications for all families of small polyominoes.
\end{abstract}
\maketitle

\section{Introduction}

A \emph{polyomino} is a finite, edge-connected set of cells of the square lattice $\Z^2$. A polyomino $P$ \emph{contains} a polyomino $Q$ if some translate of $Q$ is a subset of $P$; the cells of $P$ outside this copy may form any configuration. For a finite family $F$ of polyominoes, let $\Av(F)$ denote the set of polyominoes containing no member of $F$, counted up to translation. In January 1997 Yann David asked on the newsgroups \texttt{comp.theory} and \texttt{sci.math}~\cite{junk}:

\begin{quote}
\emph{Given a finite family of polyominoes (of any sizes), is the set of the polyominoes that do NOT contain any member of the family finite or infinite?} \dots\ is there any general solution to it? If not, is the problem [known to be] undecidable?
\end{quote}

The question was suggested by \emph{Winning Ways}~\cite{ww}. In the ensuing discussion, archived in D.~Eppstein's \emph{Geometry Junkyard}~\cite{junk}, D.~Moews observed that one may restrict attention to \emph{snakes}, polyominoes whose cell-adjacency graph is a path, and that the corresponding problem for strings is decidable by automata; but snakes carry a non-local constraint (they may not touch themselves), so the automaton argument does not apply. David reduced the question to the following guess, and wondered whether an infinite avoiding set ``can have some sort of an odd `spiral' structure'':

\begin{conjecture}[David, 1997]\label{conj:david}
If $\Av(F)$ is infinite, then there are finite move words $V,Q$ with $Q\neq\varepsilon$ such that $VQ^n$ is an $F$-avoiding snake for every $n$.
\end{conjecture}

The thread ended without a solution, and to our knowledge the problem has not been treated in the literature since. Our main result settles it.

\begin{theorem}\label{thm:main}
There is a computable map $T\mapsto F(T)$ from finite sets of Wang tiles to finite families of snakes, all of the same size and closed under rotations and reflections, such that $T$ admits an infinite snake tiling if and only if $\Av(F(T))$ is infinite. Consequently, the set of finite families $F$ with $\Av(F)$ infinite is $\Pi^0_1$-complete, under each of the three conventions (polyominoes up to translation; up to translation and rotation; up to translation, rotation and reflection).
\end{theorem}

\begin{corollary}\label{cor:intro}
Conjecture~\ref{conj:david} is false. Moreover, the maximum size of an avoider of a family of polyominoes with at most $k$ cells each, taken over all such families with finitely many avoiders, is not bounded by any computable function of $k$.
\end{corollary}

The source problem, the \emph{infinite snake tiling problem}, asks whether a finite set of Wang tiles can tile some infinite self-avoiding path so that consecutive tiles match. It was raised by Myers and studied by Ebbinghaus and by Etzion-Petruschka, Harel and Myers~\cite{ehm}, and proved undecidable by Adleman, Kari, Kari, Reishus and Sos\'ik~\cite{akkr,akkrs}; see also Kari~\cite{kari03} and, for the arithmetical classification, Aubrun and Bitar~\cite{ab23}. The proof of~\cite{akkrs} adapts the plane-filling technique of Kari's work on cellular automata~\cite{kari94}. Our reduction encodes tiles purely geometrically, in the spirit of the motif constructions of~\cite{kari03,akkrs}; the new difficulties are that polyominoes carry no labels, so all information must be carried by the shape of the snake, that snakes must be \emph{neighbour-avoiding} (not merely self-avoiding), and that the encoding must be rigid under all rotations, reflections and reversals.

A related undecidability result is due to Robilliard and Simplot~\cite{rs00}: for a \emph{regular} language of move words it is undecidable whether it contains a self-avoiding word. Their result does not apply here: the languages arising from forbidden polyominoes are defined by forbidden factors only, cannot prescribe a beginning or an end, and for them the existence of some avoiding word is trivial; the question is infinitude.

On the positive side (Section~\ref{sec:positive}) we prove that every periodic self-avoiding walk has zero net turning per period, that an avoiding snake making uniform linear progress in some direction forces a periodic avoiding snake, and that the problem is decidable, with Conjecture~\ref{conj:david} true, for a decidable class of ``directed'' families. This parallels the decidability of the snake problem restricted to two or three directions~\cite[Thm.~2]{ab23}. Finally, Section~\ref{sec:computations} reports complete computer-assisted classifications for small families, in all of which Conjecture~\ref{conj:david} does hold.

\section{Preliminaries}

\subsection{Polyominoes and snakes}
Cells are identified with points of $\Z^2$; cells $u,v$ are \emph{adjacent} if $|u-v|_1=1$. The \emph{adjacency graph} $G(P)$ of a polyomino $P$ has the cells of $P$ as vertices and adjacent pairs as edges. A \emph{snake} is a polyomino $S$ such that $G(S)$ is a path; equivalently, $S$ is the set of cells of a \emph{neighbour-avoiding walk}, a sequence of distinct cells in which consecutive cells are adjacent and non-consecutive cells are not. (Cells sharing only a corner are not adjacent. Requiring also the absence of corner contacts would make every snake straight, and the reduction below to snakes would fail.)

The moves are $\mE,\mN,\mW,\mS$. A snake with $n\ge2$ cells has exactly two \emph{move words}, $w$ and $\rev(w)$, where $\rev$ reverses the order and inverts every letter. A finite or infinite word is a \emph{snake word} if its path is a neighbour-avoiding walk. The \emph{frames} are the $16$ maps $w\mapsto g(w)$ and $w\mapsto\rev(g(w))$, where $g$ ranges over the dihedral group $D_4$ acting on letters; they form a group $\G$ and map snake words to snake words.

Throughout, $F$ is a finite family of polyominoes up to translation. For the other conventions, $F$ is replaced by its finite closure under rotations, or under rotations and reflections; this changes neither the definitions nor the arguments below. Let $\INF$ be the set of families with $\Av(F)$ infinite, and $\FIN$ its complement.

\subsection{Snake tilings}
A Wang tile set is a finite set $T$ of tiles $\tau$ with colours $\col(\tau,s)$ on the sides $s\in\{\mN,\mE,\mS,\mW\}$; tiles are not rotated. Directions are identified with sides; $\opp$ denotes the opposite side. A \emph{$T$-snake of length $r$} is a sequence of pairwise distinct positions $c_1,\dots,c_r\in\Z^2$ with $b_i:=c_{i+1}-c_i$ a unit vector, together with tiles $t_1,\dots,t_r\in T$ such that $\col(t_i,b_i)=\col(t_{i+1},\opp(b_i))$. Only consecutive tiles are required to match; this is the \emph{weak} snake tiling of~\cite{kari03}, the \emph{ribbon} of~\cite{akkrs}. One-way and two-way infinite $T$-snakes are defined analogously.

\begin{lemma}[{\cite[Thm.~3]{kari03}, \cite[Prop.~1]{ab23}}]\label{lem:compact}
For a tile set $T$, the following are equivalent: $T$ admits $T$-snakes of every finite length; $T$ admits a one-way infinite $T$-snake; $T$ admits a two-way infinite $T$-snake.
\end{lemma}

The \emph{infinite snake problem} $\ISP$ asks whether a given $T$ admits an infinite $T$-snake. No starting tile or position is prescribed (``the snake is not part of the input instance''~\cite{kari03}; the ``unseeded'' case of~\cite{akkrs}).

\begin{theorem}[\cite{akkr,akkrs}; see also \cite{kari03,ab23}]\label{thm:isp}
$\ISP$ is undecidable. In fact it is $\Pi^0_1$-complete.
\end{theorem}

Undecidability is \cite[Thm.~4.2]{akkrs}, stated as ``the set $\{T\mid T$ is a tile system and there exists an infinite $T$-ribbon$\}$ is undecidable''; see also \cite[Thm.~4]{kari03}. $\Pi^0_1$-completeness is stated in \cite[Thm.~1(2)]{ab23}. It also follows directly: $\ISP\in\Pi^0_1$ by Lemma~\ref{lem:compact} and K\"onig's lemma, and the proofs of~\cite[Thms.~4.1--4.2]{akkrs} are explicit many-one reductions from Berger's tiling problem, which is $\Pi^0_1$-complete.

\section{Reduction to snakes}\label{sec:snakes}

\begin{lemma}\label{lem:geodesic}
Let $P$ be a polyomino and $u,v\in P$ at distance $D$ in $G(P)$. The cells of a shortest $u$--$v$ path in $G(P)$ form a snake with $D+1$ cells. If $G(P)$ has diameter $D$, then $|P|\le 2D^2+2D+1$.
\end{lemma}
\begin{proof}
If two non-consecutive cells of a shortest path were adjacent, the path could be shortened. For the second claim, every cell of $P$ lies within graph distance, hence $\ell_1$-distance, $D$ of a fixed cell, and the $\ell_1$-ball of radius $D$ has $2D^2+2D+1$ cells.
\end{proof}

\begin{lemma}\label{lem:subsnake}
If $S$ is a snake and $Q\subseteq S$ is a polyomino, then $Q$ is a snake forming a contiguous segment of $S$. Hence a snake with move word $s$ contains a translate of a snake $Q$ with at least two cells if and only if $s$ has a factor equal to one of the two words of $Q$.
\end{lemma}
\begin{proof}
$G(Q)$ is the induced subgraph of the path $G(S)$ on $Q$, and connected induced subgraphs of a path are subpaths.
\end{proof}

Let $W(F)$ denote the finite, $\rev$-closed set of words of the members of $F$ that are snakes with at least two cells.

\begin{theorem}\label{thm:snakes}
For a finite family $F$ not containing the monomino, the following are equivalent:
\begin{enumerate}[label=(\roman*)]
\item $\Av(F)$ is infinite;
\item there are $F$-avoiding snakes with arbitrarily many cells;
\item there is an infinite snake word with no factor in $W(F)$;
\item there is a two-way infinite $F$-avoiding snake.
\end{enumerate}
\end{theorem}
\begin{proof}
(i)$\Rightarrow$(ii): there are finitely many polyominoes of each size, so avoiders of unbounded size exist; by Lemma~\ref{lem:geodesic} their diameters are unbounded, and each contains a snake with diameter $+1$ cells, which avoids $F$ since containment is inclusion. (ii)$\Rightarrow$(i) is trivial. (ii)$\Rightarrow$(iii): the avoiding snake words starting at the origin form a finitely branching infinite tree under the prefix order; apply K\"onig's lemma and Lemma~\ref{lem:subsnake}. (iii)$\Rightarrow$(iv): recentre the infinite word at positions $n\to\infty$ and take a convergent subsequence in the product topology; every finite window of the limit is a factor of the original word, so the limit is a two-way infinite avoiding snake. (iv)$\Rightarrow$(ii) is trivial.
\end{proof}

\begin{proposition}\label{prop:sigma1}
$\FIN$ is recursively enumerable. Indeed, $F\in\FIN$ if and only if for some $N$ every snake word of length $N-1$ has a factor in $W(F)$ (or $F$ contains the monomino); and then every avoider has at most $2(N-2)^2+2(N-2)+1$ cells.
\end{proposition}
\begin{proof}
Immediate from Theorem~\ref{thm:snakes} and Lemma~\ref{lem:geodesic}.
\end{proof}

\begin{lemma}\label{lem:periodic}
For finite words $V,Q$ with $Q\neq\varepsilon$, it is decidable whether $VQ^\omega$ is an $F$-avoiding snake word. If the displacement $d$ of $Q$ is zero, it is not; otherwise it is if and only if $VQ^K$ is one, where $K=\max(\lceil(|Q|+|V|+1)/|d|_1\rceil,\lceil \ell/|Q|\rceil)+2$ and $\ell$ is the length of the longest word in $W(F)$.
\end{lemma}
\begin{proof}
Two cells of the periodic tail whose indices differ by $mq+s$ ($q=|Q|$, $0\le s<q$) differ by $md+e$ with $|e|_1\le q-1$, hence are at $\ell_1$-distance at least $2$ once $m\ge (q+1)/|d|_1$. A tail cell in period $m$ is at distance at least $m|d|_1-(q-1)-|V|\ge2$ from every cell of $V$ once $m\ge(q+|V|+1)/|d|_1$. All other potential contacts are translates of pairs within $VQ^K$, and every factor of length at most $\ell$ of $VQ^\omega$ occurs in $VQ^K$.
\end{proof}

\begin{corollary}\label{cor:conditional}
If Conjecture~\ref{conj:david} held, $\FIN$ would be decidable.
\end{corollary}
\begin{proof}
Run in parallel the search of Proposition~\ref{prop:sigma1} and a search for $(V,Q)$ as in Lemma~\ref{lem:periodic}.
\end{proof}

\section{The reduction}\label{sec:reduction}

Fix a Wang tile set $T=\{\tau_0,\dots,\tau_{n-1}\}$. Put
\[
m=n+12,\qquad k=2m+1,\qquad h_\mW=2,\ h_\mS=3,\ h_\mE=4,\ h_\mN=5.
\]
A \emph{macro cell} is a $k\times k$ square of cells with local coordinates $[0,2m]^2$, side midpoints $\mW=(0,m)$, $\mE=(2m,m)$, $\mS=(m,0)$, $\mN=(m,2m)$, and centre $(m,m)$. Let $\rho_a$ denote the counterclockwise rotation by $0^\circ,90^\circ,180^\circ,270^\circ$ for $a=\mW,\mS,\mE,\mN$; it maps the side $\mW$ to $a$ and acts on move letters.

\begin{definition}[Blocks]
For $t\in\{0,\dots,n-1\}$ and sides $a\ne b$, let $b'=\rho_a^{-1}(b)\in\{\mE,\mN,\mS\}$ and
\[
\omega(t,a,b')=\mE^{3}\;\mN\mE^2\mS\;\mE^{2}\;\mN^{h_a}\mE^{2+t}\mS^{h_a}\;\mE^{\,n+3-t}\;(b')^{m},\qquad
\beta(t,a,b)=\rho_a\bigl(\omega(t,a,b')\bigr)\,b.
\]
\end{definition}

\begin{figure}[t]
\centering
\begin{tikzpicture}[scale=0.16]
\draw[gray!60,very thin] (0,0) grid (29,29);
\draw[thick] (0,0) rectangle (29,29);
\fill[black!75] (0,14) rectangle ++(1,1);
\fill[black!75] (1,14) rectangle ++(1,1);
\fill[black!75] (2,14) rectangle ++(1,1);
\fill[black!75] (3,14) rectangle ++(1,1);
\fill[black!75] (3,15) rectangle ++(1,1);
\fill[black!75] (4,15) rectangle ++(1,1);
\fill[black!75] (5,15) rectangle ++(1,1);
\fill[black!75] (5,14) rectangle ++(1,1);
\fill[black!75] (6,14) rectangle ++(1,1);
\fill[black!75] (7,14) rectangle ++(1,1);
\fill[black!75] (7,15) rectangle ++(1,1);
\fill[black!75] (7,16) rectangle ++(1,1);
\fill[black!75] (8,16) rectangle ++(1,1);
\fill[black!75] (9,16) rectangle ++(1,1);
\fill[black!75] (10,16) rectangle ++(1,1);
\fill[black!75] (10,15) rectangle ++(1,1);
\fill[black!75] (10,14) rectangle ++(1,1);
\fill[black!75] (11,14) rectangle ++(1,1);
\fill[black!75] (12,14) rectangle ++(1,1);
\fill[black!75] (13,14) rectangle ++(1,1);
\fill[black!75] (14,14) rectangle ++(1,1);
\fill[black!75] (14,15) rectangle ++(1,1);
\fill[black!75] (14,16) rectangle ++(1,1);
\fill[black!75] (14,17) rectangle ++(1,1);
\fill[black!75] (14,18) rectangle ++(1,1);
\fill[black!75] (14,19) rectangle ++(1,1);
\fill[black!75] (14,20) rectangle ++(1,1);
\fill[black!75] (14,21) rectangle ++(1,1);
\fill[black!75] (14,22) rectangle ++(1,1);
\fill[black!75] (14,23) rectangle ++(1,1);
\fill[black!75] (14,24) rectangle ++(1,1);
\fill[black!75] (14,25) rectangle ++(1,1);
\fill[black!75] (14,26) rectangle ++(1,1);
\fill[black!75] (14,27) rectangle ++(1,1);
\fill[black!75] (14,28) rectangle ++(1,1);
\draw[red,thick] (14,14) rectangle ++(1,1);

\end{tikzpicture}
\caption{The block $\beta(1,\mW,\mN)$ for $n=2$ (without its connecting move) inside its $29\times29$ macro cell; the centre is outlined. The small bump identifies the frame; the height of the second bump records the entry side, its width the tile.}
\label{fig:block}
\end{figure}
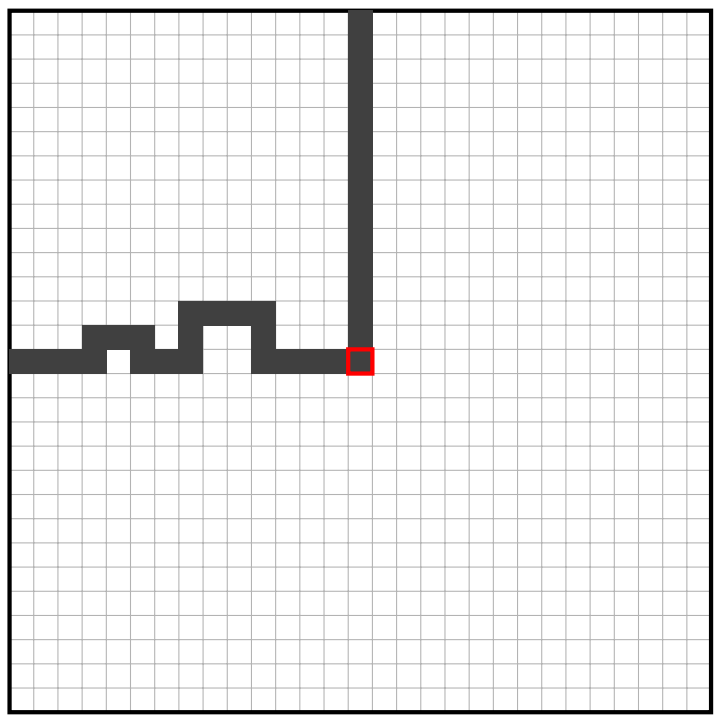

Placed at the $\mW$-midpoint, $\omega(t,\mW,b')$ runs along the middle row, makes a first bump of height $1$ over $x\in[3,5]$, a second bump of height $h_\mW$ and width $2+t$ over $x\in[7,9+t]$, reaches the centre (note $9+t\le m-4$), and leaves along the exit arm to the $b'$-midpoint (Figure~\ref{fig:block}). The final letter of $\beta$ is a \emph{connecting move} into the next macro cell. Blocks have length $2m+2h_a+3\in[2m+7,2m+13]$; write $B_{\max}=2m+13$.

A \emph{valid concatenation} is a word $c=\beta(t_1,a_1,b_1)\cdots\beta(t_r,a_r,b_r)$ with $a_i\ne b_i$, $a_{i+1}=\opp(b_i)$ and $\col(\tau_{t_i},b_i)=\col(\tau_{t_{i+1}},a_{i+1})$. Its \emph{macro path} is $c_1=0$, $c_{i+1}=c_i+b_i$ ($1\le i\le r$); note that $c_{r+1}$ is the macro cell entered by the last connecting move. The internal part of block $i$ lies in $c_i$, and its connecting move ends at the entry midpoint of $c_{i+1}$.

Let $L=3B_{\max}$ and let $A$ be the set of length-$L$ factors of all words $g(c)$, $g\in\G$, $c$ a valid concatenation. Define
\[
F(T)=\{\,\text{snakes with $L+1$ cells whose words are not in }A\,\}.
\]
Since $A$ is $\G$-invariant, $F(T)$ is well defined and closed under rotations and reflections. It is finite, and computable from $T$: whether a word of length $L$ lies in $A$ can be decided by inspecting the finitely many valid concatenations with at most $L/(2m+7)+2$ blocks.

\begin{lemma}[geometry]\label{lem:geometry}
The internal path of each block is a snake from the $a$-midpoint to the $b$-midpoint, all of whose other cells lie in the interior $[1,2m-1]^2$, and it passes through the centre.
\end{lemma}
\begin{proof}
By rotation it suffices to take $a=\mW$. The cells are the middle row at $x\in[0,3]\cup[5,7]\cup[9+t,m]$ (and $[m,2m]$ if $b'=\mE$), the first bump (row $m+1$, $x\in[3,5]$), the second bump (columns $x=7$ and $x=9+t$ up to row $m+h$, and row $m+h$ for $x\in[7,9+t]$), and the exit arm. The runs of the middle row are separated by gaps; bump columns are at least $2$ apart; the second bump's top is at height $h\ge2$; the two bumps are $2$ apart; and the exit arm is at distance at least $4$ from the bumps and entirely above or below them. Hence no two non-consecutive cells are adjacent. Rows used are at most $m+5\le 2m-1$.
\end{proof}

\begin{lemma}[runs]\label{lem:runs}
Let $R=m+4$. In a valid concatenation, every maximal run except the first and the last is either a \emph{boundary run} (exit arm of $\beta_i$, connecting move, and first three letters of $\beta_{i+1}$), of length in $[R,2m-5]$, or a \emph{body run}, of length at most $\max(n+3,5)<R$. The only runs of length $1$ are the two vertical runs of each first bump.
\end{lemma}
\begin{proof}
Read off from $\omega$: boundary runs have length $m+4$ (turning block) or $2m-5-t\ge m+8$ (straight block); body runs have lengths $1,2,1,2,h_a,2+t,h_a$ and, for turning blocks, $n+3-t\ge4$.
\end{proof}

Let $\sigma_a=\rho_a(\mE^3\mN\mE^2\mS\mE^2\mN^{h_a}\mE)$, the \emph{signature} of a block with entry side $a$.

\begin{lemma}[frame rigidity]\label{lem:rigid}
If $f(\sigma_a)$ occurs in a valid concatenation $c$ for some $f\in\G$ and side $a$, then $f=\mathrm{id}$ and the occurrence is the signature of a block of $c$ with entry side $a$.
\end{lemma}
\begin{proof}
The word $u=f(\sigma_a)$ has exactly two internal runs of length $1$, separated by one run of length $2$; these are maximal runs of $c$, so by Lemma~\ref{lem:runs} they are the vertical runs of one first bump of $c$, in a block with entry side $a'$. Hence $\rho_{a'}^{-1}f\rho_a$ fixes the word $\mE\mN\mE\mE\mS\mE$. A direct computation of its $16$ images shows that its stabiliser in $\G$ is $\{\mathrm{id},\rev\circ m_V\}$, where $m_V$ exchanges $\mE$ and $\mW$. If $f\rho_a=\rho_{a'}$, comparing the letters after the first bump gives $h_a=h_{a'}$, so $a=a'$ and $f=\mathrm{id}$. If $f\rho_a=\rho_{a'}\circ\rev\circ m_V$, then $u=\rho_{a'}(\mE\mS^{h_a}\mE^2\mN\mE^2\mS\mE^3)$, whose two letters after the first-bump factor are $\rho_{a'}(\mE\mE)$, whereas in $c$ they are $\rho_{a'}(\mE\mN)$; a contradiction.
\end{proof}

\begin{lemma}[decoding]\label{lem:decode}
Let $w$ be a word of length at least $L$ all of whose length-$L$ factors lie in $A$. Then $g^{-1}(w)$ is a factor of a valid concatenation for some $g\in\G$; if $|w|\ge(r+4)B_{\max}$, it contains $r$ consecutive complete blocks.
\end{lemma}
\begin{proof}
\emph{One frame.} Each length-$L$ factor $u$ of $w$ is a factor of some $g_u(c_u)$. Signature images occur in $g(c)$ once per block, at most $B_{\max}$ apart and within $B_{\max}$ of either end, so every factor of $g(c)$ of length at least $2B_{\max}$ contains one. Two consecutive factors $u,u'$ of $w$ overlap in $L-1\ge2B_{\max}$ letters, hence share some $g_u(\sigma_a)$; applying Lemma~\ref{lem:rigid} to $g_{u'}^{-1}g_u(\sigma_a)$, which occurs in $c_{u'}$, gives $g_u=g_{u'}$. So a single $g$ serves for all factors, and every length-$L$ factor of $w'=g^{-1}(w)$ is a factor of a valid concatenation.

\emph{Parsing.} A maximal run of $w'$ of length at least $R$, not at either end of $w'$, has length at most $2m-5<L-2$, so it lies with its two neighbouring letters inside a single window, and by Lemma~\ref{lem:runs} it is a boundary run of that window's concatenation. Cut $w'$ three letters before the end of each such run. Consecutive cuts are at most $B_{\max}$ apart, and the stretch from the letter before the boundary run preceding one cut to the letter after the run following the next-but-one cut has length at most $(2m-5)+2B_{\max}+5<L$. It therefore lies in one window, in which the cuts are block boundaries, so the words between consecutive cuts are consecutive blocks of a valid concatenation. Each block determines $(t,a,b)$ (from its first letter, last letter and second-bump width), so consecutive blocks of $w'$ form valid pairs. The parts before the first cut and after the last cut have length at most $(2m-5)+B_{\max}$ and lie, together with the adjacent complete block, in one window, where they are a suffix (resp.\ prefix) of the neighbouring blocks of a valid concatenation. Cuts occur everywhere except within $2m+B_{\max}$ of the ends, which gives the count.
\end{proof}

\begin{lemma}[macro versus micro]\label{lem:macro}
Consider a valid concatenation of $r$ blocks.
\begin{enumerate}[label=(\alph*)]
\item If its path is a snake, then $c_1,\dots,c_r$ are pairwise distinct.
\item If $c_1,\dots,c_{r+1}$ are pairwise distinct, then its path is a snake.
\end{enumerate}
\end{lemma}
\begin{proof}
(a) If $c_i=c_j$ with $i<j\le r$, both blocks pass through the centre of that macro cell. (b) The internal part of block $i$ lies in $c_i$, and its connecting move ends in $c_{i+1}$; as the $c_i$ are distinct, all cells are distinct, and each block is a snake by Lemma~\ref{lem:geometry}. If cells $x,y$ of different blocks $i\ne j$ are adjacent, they lie in adjacent macro cells, on their common side, and are not interior; by Lemma~\ref{lem:geometry} they are the midpoints of the facing sides, which are entry or exit sides of their blocks. If the side of $c_i$ is $b_i$, then $c_j=c_{i+1}$, so $j=i+1$ and $x,y$ are joined by the connecting move; symmetrically for $a_i$. The final cell, in $c_{r+1}$, is adjacent only to its predecessor.
\end{proof}

The hypothesis $c_{r+1}\notin\{c_1,\dots,c_r\}$ in (b) cannot be dropped: four blocks going around a $2\times2$ square of macro cells return to their own first cell.

\begin{theorem}\label{thm:reduction}
For every finite Wang tile set $T$, the set $T$ admits an infinite snake if and only if $\Av(F(T))$ is infinite. This holds under each of the three conventions.
\end{theorem}
\begin{proof}
($\Rightarrow$) By Lemma~\ref{lem:compact}, $T$-snakes of length $r+2$ exist for every $r$. Tiles $2,\dots,r+1$ have entry and exit sides and give a valid concatenation of $r$ blocks whose macro cells $c_1,\dots,c_{r+1}$ are the positions of tiles $2,\dots,r+2$, hence pairwise distinct. By Lemma~\ref{lem:macro}(b) its path is a snake, and its length-$L$ factors lie in $A$ by definition. A member of $F(T)$ contained in it would be an $(L+1)$-cell window (Lemma~\ref{lem:subsnake}), whose words lie in $A$; so it avoids $F(T)$. Since $r$ is arbitrary, Theorem~\ref{thm:snakes} applies.

($\Leftarrow$) By Theorem~\ref{thm:snakes} there are $F(T)$-avoiding snake words $w$ of every length, and all their length-$L$ factors lie in $A$. By Lemma~\ref{lem:decode}, $g^{-1}(w)$ contains $r\ge|w|/B_{\max}-4$ consecutive complete blocks of a valid concatenation; it is still a snake word, so by Lemma~\ref{lem:macro}(a) their macro cells are distinct, which yields a $T$-snake of length $r$. Lemma~\ref{lem:compact} gives an infinite $T$-snake. Since $F(T)$ is closed under rotations and reflections, the three conventions agree.
\end{proof}

\section{Consequences}\label{sec:consequences}

\begin{corollary}
$\INF$ is $\Pi^0_1$-complete and $\FIN$ is $\Sigma^0_1$-complete, under each convention, even for families of snakes of a single size closed under rotations and reflections.
\end{corollary}
\begin{proof}
$T\mapsto F(T)$ is a computable many-one reduction from $\ISP$ to $\INF$, and $\ISP$ is $\Pi^0_1$-hard (Theorem~\ref{thm:isp}); $\INF\in\Pi^0_1$ by Proposition~\ref{prop:sigma1}.
\end{proof}

\begin{corollary}\label{cor:david}
Conjecture~\ref{conj:david} is false: some finite family $F$ has infinitely many avoiders but no avoiding snake with an eventually periodic move word. For such $F$, the set of infinite avoiding move words is a nonempty closed set without ultimately periodic points; in particular it is not $\omega$-regular.
\end{corollary}
\begin{proof}
The set $\PER\subseteq\INF$ of families admitting an avoiding $VQ^\omega$ is recursively enumerable by Lemma~\ref{lem:periodic}. If $\PER=\INF$, then $\INF$ would be both r.e.\ and co-r.e., hence decidable. The last claim follows from B\"uchi's theorem that nonempty $\omega$-regular languages contain ultimately periodic words.
\end{proof}

The proof is non-constructive; we do not know an explicit counterexample.

\begin{corollary}
Let $\mathrm{BB}(k)$ be the largest size of an avoider of a family $F$ of polyominoes with at most $k$ cells each, over all such $F$ with $\Av(F)$ finite. Then $\mathrm{BB}$ is not bounded by any computable function.
\end{corollary}
\begin{proof}
If $\mathrm{BB}\le f$ with $f$ computable, $F$ would be finite exactly when no avoiding snake with $f(k)+1$ cells exists, which is decidable.
\end{proof}

\section{Positive results}\label{sec:positive}

The \emph{cyclic turning} $\tau(Q)$ of a nonempty word $Q$ is the number of left turns minus the number of right turns in the cyclic sequence $Q_1\cdots Q_{|Q|}Q_1$.

\begin{lemma}\label{lem:turning}
If $Q^\omega$ is self-avoiding, then $\tau(Q)=0$.
\end{lemma}
\begin{proof}
Let $\gamma:\mathbb R\to\mathbb R^2$ be the unit-speed polygonal curve through the cells of the two-way periodic path, so $\gamma(t+q)=\gamma(t)+d$ with $q=|Q|$ and $d\ne0$; it is injective. For $t_0\notin\Z$, $0<\varepsilon<1$ and $N\ge2$, consider the convex region $R_N=\{(s,t):t_0\le s\le t_0+q,\ s+\varepsilon\le t\le t_0+Nq\}$, on which $\theta(s,t)=\arg(\gamma(t)-\gamma(s))$ has a continuous lift with zero total change around $\partial R_N$. Along the side $t=s+\varepsilon$ the change is $\frac{\pi}{2}\tau(Q)$, since across each corner the secant sweeps the quarter turn. By periodicity the two vertical sides together contribute the change of $\arg(\gamma(t)-\gamma(t_0))$ over one period near $t=t_0+Nq$, and the top side the change of $\arg(\gamma(t_0+Nq)-\gamma(s))$; both vectors stay within distance $q$ of $(N-1)d$ resp.\ $Nd$, so both changes are $O(1/N)$. Hence $\tau(Q)=0$.
\end{proof}

\begin{theorem}\label{thm:ballistic}
Let $y$ be an infinite $F$-avoiding snake with path $(p_i)$, and suppose there are a linear functional $\varphi$ and constants $c>0$, $D\ge0$ such that $\varphi(p_j)-\varphi(p_i)\ge c(j-i)-D$ for all $i\le j$. Then some $Q^\omega$ is an $F$-avoiding snake.
\end{theorem}
\begin{proof}
Let $M=\max(|\varphi(e_1)|,|\varphi(e_2)|)$, $c'=c/2$, $T=\lceil (M+2D)/c'\rceil$, $K=\max(\ell,T)+1$ and $N_0=\max(K,\lceil2D/c\rceil)$. By pigeonhole, some word of length $2K$ occurs as $y_{n-K+1}\cdots y_{n+K}$ for infinitely many $n\ge K$; pick two such $n<n'$ with $N=n'-n\ge N_0$, and let $Q=y_{n+1}\cdots y_{n'}$. One checks that the path of $Q^\omega$ is uniformly ballistic with constants $(c',2D)$, so any two cells at distance at most $1$ have indices differing by at most $T<N$. They then lie either in one copy of $p_n\cdots p_{n'}$, or within distance $T<K$ of a junction, where by the choice of $n,n'$ the path of $Q^\omega$ is a translate of a stretch of $y$. Both are impossible since $y$ is a snake. The same argument shows that every factor of length at most $\ell$ of $Q^\omega$ is a factor of $y$.
\end{proof}

Let $\ell$ be the length of the longest word in $W(F)$, and let $G_F$ be the graph whose vertices are the avoiding snake words of length $\ell$, with an edge $u\to v$ labelled $v_\ell$ when $u_{2..\ell}=v_{1..\ell-1}$ and $uv_\ell$ is an avoiding snake word. A strongly connected component $H$ is \emph{directed} if some linear functional is positive on the displacements of all its cycles (equivalently, $0$ is not in the convex hull of the displacements of its simple cycles, which is decidable). Call $F$ \emph{directed} if all nontrivial components of $G_F$ are directed.

\begin{theorem}\label{thm:directed}
If $H$ is directed, the infinite avoiding snake words whose walks stay in $H$ form a shift of finite type, computable from $F$. Consequently, for directed $F$, $\Av(F)$ is infinite if and only if some periodic $Q^\omega$ is an avoiding snake; the class of directed families is decidable, and on it $\FIN$ is decidable and Conjecture~\ref{conj:david} holds.
\end{theorem}
\begin{proof}
Let $c_0>0$ be the minimum of $\varphi(d(C))/|C|$ over simple cycles $C$ of $H$ (note $c_0\le M$). Decomposing a walk in $H$ into a simple path and simple cycles gives $\varphi(p_j)-\varphi(p_i)\ge c_0(j-i)-D$ with $D=(M+c_0)(|V(H)|-1)+2M\ell$. Hence two cells whose indices differ by at least $T=\lfloor (M+D)/c_0\rfloor+1$ are neither equal nor adjacent, and a word whose walk stays in $H$ is a snake word if and only if all its factors of length $T$ are. A walk of an infinite avoiding snake eventually stays in one component; a nonempty shift of finite type has periodic points; and nonemptiness is decidable.
\end{proof}

By Theorem~\ref{thm:directed}, in a counterexample to Conjecture~\ref{conj:david} every infinite avoiding snake eventually lives in a non-directed component, so it is not uniformly ballistic.

\section{Computations}\label{sec:computations}

For a family of polyominoes with at most $k$ cells each, a snake with at least $k$ cells avoids $F$ if and only if each of its $k$-cell sub-snakes lies in the \emph{allowed set} of $k$-cell snakes that neither belong to $F$ nor contain a member of $F$. Infinitude is monotone in the allowed set. We enumerated periodic avoiding snakes to obtain \emph{witness sets} (the windows used by a periodic snake), explored all witness-free allowed sets depth-first, and proved each maximal one finite by exhaustive search, adding longer witnesses whenever a search did not terminate. Table~\ref{tab:class} summarises the results; no case remained unresolved.

\begin{table}[t]
\centering\small
\begin{tabular}{@{}lrrrrr@{}}
\toprule
windows & classes & infinite & min.\ witn.\ & longest & largest\\
 & & allowed sets & (max period) & finite snake & finite avoider\\
\midrule
4, fixed & 14 & 14\,863 of $2^{14}$ & 10 (4) & 9 & 9\\
5, free & 7 & 116 of $2^{7}$ & 7 (6) & 7 & 8\\
5, one-sided & 10 & 944 of $2^{10}$ & 11 (6) & 12 & 15\\
6, free & 13 & 7\,928 of $2^{13}$ & 13 (12) & 22 & 23\\
5, fixed & 34 & -- & 384 (15) & 25 & --\\
6, one-sided & 24 & 15\,692\,496 of $2^{24}$ & 80 (16) & 41 & --\\
7, free & 31 & -- & 80 (34) & 55 & --\\
\bottomrule
\end{tabular}
\caption{Complete classification of all families of small polyominoes. ``Fixed'', ``one-sided'' and ``free'' refer to polyominoes up to translation, rotation, and rotation and reflection. Sizes are in cells; ``--'' means not computed.}
\label{tab:class}
\end{table}

\begin{theorem}[computer-assisted]
Let $F$ be a finite family of fixed polyominoes with at most $5$ cells each, of one-sided polyominoes with at most $6$ cells, or of free polyominoes with at most $7$ cells. Then $\Av(F)$ is infinite if and only if some periodic avoiding snake exists, of period at most $15$, $16$ or $34$ respectively; otherwise every avoiding snake has at most $25$, $41$ or $55$ cells. In particular Conjecture~\ref{conj:david} holds for all these families.
\end{theorem}

Minimal periodic witnesses can be long: one family of $7$-cell free windows requires period $34$ (Figure~\ref{fig:witness}). The extremal finite cases are double spirals (Figure~\ref{fig:spiral}), echoing David's speculation; a randomised search among $7$-cell fixed windows found a finite family whose longest avoiding snake has $117$ cells. We also confirmed both examples given by Moews in~\cite{junk}.

\begin{figure}[t]
\centering
\begin{minipage}{0.45\textwidth}\centering\begin{tikzpicture}[scale=0.13]
\fill[black!75] (0,0) rectangle ++(1,1);
\fill[black!75] (1,0) rectangle ++(1,1);
\fill[black!75] (2,0) rectangle ++(1,1);
\fill[black!75] (3,0) rectangle ++(1,1);
\fill[black!75] (3,1) rectangle ++(1,1);
\fill[black!75] (3,2) rectangle ++(1,1);
\fill[black!75] (4,2) rectangle ++(1,1);
\fill[black!75] (4,3) rectangle ++(1,1);
\fill[black!75] (5,3) rectangle ++(1,1);
\fill[black!75] (6,3) rectangle ++(1,1);
\fill[black!75] (6,4) rectangle ++(1,1);
\fill[black!75] (6,5) rectangle ++(1,1);
\fill[black!75] (6,6) rectangle ++(1,1);
\fill[black!75] (5,6) rectangle ++(1,1);
\fill[black!75] (4,6) rectangle ++(1,1);
\fill[black!75] (4,5) rectangle ++(1,1);
\fill[black!75] (3,5) rectangle ++(1,1);
\fill[black!75] (2,5) rectangle ++(1,1);
\fill[black!75] (2,6) rectangle ++(1,1);
\fill[black!75] (2,7) rectangle ++(1,1);
\fill[black!75] (2,8) rectangle ++(1,1);
\fill[black!75] (3,8) rectangle ++(1,1);
\fill[black!75] (4,8) rectangle ++(1,1);
\fill[black!75] (4,9) rectangle ++(1,1);
\fill[black!75] (5,9) rectangle ++(1,1);
\fill[black!75] (5,10) rectangle ++(1,1);
\fill[black!75] (5,11) rectangle ++(1,1);
\fill[black!75] (6,11) rectangle ++(1,1);
\fill[black!75] (7,11) rectangle ++(1,1);
\fill[black!75] (8,11) rectangle ++(1,1);
\fill[black!75] (8,10) rectangle ++(1,1);
\fill[black!75] (8,9) rectangle ++(1,1);
\fill[black!75] (7,9) rectangle ++(1,1);
\fill[black!75] (7,8) rectangle ++(1,1);
\fill[black!75] (7,7) rectangle ++(1,1);
\fill[black!75] (8,7) rectangle ++(1,1);
\fill[black!75] (9,7) rectangle ++(1,1);
\fill[black!75] (10,7) rectangle ++(1,1);
\fill[black!75] (10,8) rectangle ++(1,1);
\fill[black!75] (10,9) rectangle ++(1,1);
\fill[black!75] (11,9) rectangle ++(1,1);
\fill[black!75] (11,10) rectangle ++(1,1);
\fill[black!75] (12,10) rectangle ++(1,1);
\fill[black!75] (13,10) rectangle ++(1,1);
\fill[black!75] (13,11) rectangle ++(1,1);
\fill[black!75] (13,12) rectangle ++(1,1);
\fill[black!75] (13,13) rectangle ++(1,1);
\fill[black!75] (12,13) rectangle ++(1,1);
\fill[black!75] (11,13) rectangle ++(1,1);
\fill[black!75] (11,12) rectangle ++(1,1);
\fill[black!75] (10,12) rectangle ++(1,1);
\fill[black!75] (9,12) rectangle ++(1,1);
\fill[black!75] (9,13) rectangle ++(1,1);
\fill[black!75] (9,14) rectangle ++(1,1);
\fill[black!75] (9,15) rectangle ++(1,1);
\fill[black!75] (10,15) rectangle ++(1,1);
\fill[black!75] (11,15) rectangle ++(1,1);
\fill[black!75] (11,16) rectangle ++(1,1);
\fill[black!75] (12,16) rectangle ++(1,1);
\fill[black!75] (12,17) rectangle ++(1,1);
\fill[black!75] (12,18) rectangle ++(1,1);
\fill[black!75] (13,18) rectangle ++(1,1);
\fill[black!75] (14,18) rectangle ++(1,1);
\fill[black!75] (15,18) rectangle ++(1,1);
\fill[black!75] (15,17) rectangle ++(1,1);
\fill[black!75] (15,16) rectangle ++(1,1);
\fill[black!75] (14,16) rectangle ++(1,1);
\fill[black!75] (14,15) rectangle ++(1,1);
\fill[black!75] (14,14) rectangle ++(1,1);
\fill[black!75] (15,14) rectangle ++(1,1);
\fill[black!75] (16,14) rectangle ++(1,1);
\fill[black!75] (17,14) rectangle ++(1,1);
\fill[black!75] (17,15) rectangle ++(1,1);
\fill[black!75] (17,16) rectangle ++(1,1);
\fill[black!75] (18,16) rectangle ++(1,1);
\fill[black!75] (18,17) rectangle ++(1,1);
\fill[black!75] (19,17) rectangle ++(1,1);
\fill[black!75] (20,17) rectangle ++(1,1);
\fill[black!75] (20,18) rectangle ++(1,1);
\fill[black!75] (20,19) rectangle ++(1,1);
\fill[black!75] (20,20) rectangle ++(1,1);
\fill[black!75] (19,20) rectangle ++(1,1);
\fill[black!75] (18,20) rectangle ++(1,1);
\fill[black!75] (18,19) rectangle ++(1,1);
\fill[black!75] (17,19) rectangle ++(1,1);
\fill[black!75] (16,19) rectangle ++(1,1);
\fill[black!75] (16,20) rectangle ++(1,1);
\fill[black!75] (16,21) rectangle ++(1,1);
\fill[black!75] (16,22) rectangle ++(1,1);
\fill[black!75] (17,22) rectangle ++(1,1);
\fill[black!75] (18,22) rectangle ++(1,1);
\fill[black!75] (18,23) rectangle ++(1,1);
\fill[black!75] (19,23) rectangle ++(1,1);
\fill[black!75] (19,24) rectangle ++(1,1);
\fill[black!75] (19,25) rectangle ++(1,1);
\fill[black!75] (20,25) rectangle ++(1,1);
\fill[black!75] (21,25) rectangle ++(1,1);
\fill[black!75] (22,25) rectangle ++(1,1);
\fill[black!75] (22,24) rectangle ++(1,1);
\fill[black!75] (22,23) rectangle ++(1,1);
\fill[black!75] (21,23) rectangle ++(1,1);
\fill[black!75] (21,22) rectangle ++(1,1);
\fill[black!75] (21,21) rectangle ++(1,1);
\fill[white] (0.5,0.5) circle (0.25);

\end{tikzpicture}\caption{Three periods of a minimal periodic witness of period 34 ($7$-cell free windows).}\label{fig:witness}\end{minipage}\hfill
\begin{minipage}{0.45\textwidth}\centering\begin{tikzpicture}[scale=0.28]
\fill[black!75] (0,0) rectangle ++(1,1);
\fill[black!75] (1,0) rectangle ++(1,1);
\fill[black!75] (2,0) rectangle ++(1,1);
\fill[black!75] (2,1) rectangle ++(1,1);
\fill[black!75] (2,2) rectangle ++(1,1);
\fill[black!75] (3,2) rectangle ++(1,1);
\fill[black!75] (3,3) rectangle ++(1,1);
\fill[black!75] (4,3) rectangle ++(1,1);
\fill[black!75] (5,3) rectangle ++(1,1);
\fill[black!75] (5,4) rectangle ++(1,1);
\fill[black!75] (5,5) rectangle ++(1,1);
\fill[black!75] (4,5) rectangle ++(1,1);
\fill[black!75] (3,5) rectangle ++(1,1);
\fill[black!75] (2,5) rectangle ++(1,1);
\fill[black!75] (1,5) rectangle ++(1,1);
\fill[black!75] (1,4) rectangle ++(1,1);
\fill[black!75] (1,3) rectangle ++(1,1);
\fill[black!75] (0,3) rectangle ++(1,1);
\fill[black!75] (0,2) rectangle ++(1,1);
\fill[black!75] (-1,2) rectangle ++(1,1);
\fill[black!75] (-2,2) rectangle ++(1,1);
\fill[black!75] (-2,1) rectangle ++(1,1);
\fill[black!75] (-2,0) rectangle ++(1,1);
\fill[black!75] (-2,-1) rectangle ++(1,1);
\fill[black!75] (-2,-2) rectangle ++(1,1);
\fill[black!75] (-1,-2) rectangle ++(1,1);
\fill[black!75] (0,-2) rectangle ++(1,1);
\fill[black!75] (0,-3) rectangle ++(1,1);
\fill[black!75] (1,-3) rectangle ++(1,1);
\fill[black!75] (1,-4) rectangle ++(1,1);
\fill[black!75] (1,-5) rectangle ++(1,1);
\fill[black!75] (2,-5) rectangle ++(1,1);
\fill[black!75] (3,-5) rectangle ++(1,1);
\fill[black!75] (4,-5) rectangle ++(1,1);
\fill[black!75] (5,-5) rectangle ++(1,1);
\fill[black!75] (5,-4) rectangle ++(1,1);
\fill[black!75] (5,-3) rectangle ++(1,1);
\fill[black!75] (6,-3) rectangle ++(1,1);
\fill[black!75] (6,-2) rectangle ++(1,1);
\fill[black!75] (7,-2) rectangle ++(1,1);
\fill[black!75] (8,-2) rectangle ++(1,1);
\fill[black!75] (8,-1) rectangle ++(1,1);
\fill[black!75] (8,0) rectangle ++(1,1);
\fill[black!75] (8,1) rectangle ++(1,1);
\fill[black!75] (8,2) rectangle ++(1,1);
\fill[black!75] (7,2) rectangle ++(1,1);
\fill[black!75] (6,2) rectangle ++(1,1);
\fill[black!75] (6,1) rectangle ++(1,1);
\fill[black!75] (6,0) rectangle ++(1,1);
\fill[black!75] (5,0) rectangle ++(1,1);
\fill[black!75] (5,-1) rectangle ++(1,1);
\fill[black!75] (4,-1) rectangle ++(1,1);
\fill[black!75] (3,-1) rectangle ++(1,1);
\fill[black!75] (3,-2) rectangle ++(1,1);
\fill[black!75] (3,-3) rectangle ++(1,1);
\fill[white] (0.5,0.5) circle (0.25);

\end{tikzpicture}\caption{A longest (55-cell) avoiding snake for an extremal family of $7$-cell free windows.}\label{fig:spiral}\end{minipage}
\end{figure}

The construction of Section~\ref{sec:reduction} was also checked by computer: Lemmas~\ref{lem:geometry} and~\ref{lem:runs} for all blocks with $n\le30$ and $n\le12$; Lemma~\ref{lem:rigid} exhaustively for $n\le10$; and Lemma~\ref{lem:decode} exhaustively for $n\le2$, by verifying that every length-$L$ window in all $16$ frames decodes uniquely and that overlapping windows agree. All computations were reproduced by an independent re-implementation. Code and data are available at \url{https://doi.org/10.5281/zenodo.24707141}.

\section{Open problems}

\begin{enumerate}[leftmargin=*]
\item Find an explicit family $F$ with infinitely many avoiders but no eventually periodic avoiding snake. By the computations above, none exists among families of fixed polyominoes with at most $5$ cells, one-sided with at most $6$, or free with at most $7$.
\item Is the problem still undecidable for families of bounded cardinality? (For a single polyomino it is trivial.)
\item Is it decidable whether a family admits an eventually periodic avoiding snake?
\item Prove that if $QQ$ is a snake word then so is $Q^\omega$. This holds for all $|Q|\le 20$ by exhaustive search, and was already asserted by David in~\cite{junk}.
\item Does $|$net turning$|=O(\sqrt{n})$ hold for neighbour-avoiding walks of length $n$? This would imply that, for every family with infinitely many avoiders, the component of $G_F$ in which an infinite avoiding snake eventually lives cannot have all its cycles turning in the same direction.
\end{enumerate}

\section*{Acknowledgements}
I thank Jarkko Kari for looking at the reduction, for confirming that the weak snake tiling problem proved undecidable in~\cite{akkr,akkrs} is the appropriate source, and for suggesting venues.

\section*{Use of AI tools}
This work was developed with substantial assistance from an AI assistant (Claude, Anthropic), which was used for exploring the problem, drafting proofs, writing and running code, and preparing the manuscript. An independent AI-assisted review of the proofs against the cited sources and an independent re-implementation of all computations were also carried out; they led to a correction of Lemma~\ref{lem:macro}. The author has checked the arguments and takes full responsibility for the content.

\end{document}